\documentclass[11pt,a4paper]{article}

\usepackage{amsmath,amsthm,amssymb,graphicx}

\newcommand{\bb}[1]{\textup{\textbf{#1}}}
\newcommand{\trans}{^\mathsf{T}}
\newcommand{\nth}[1]{#1^\textrm{th}}
\newcommand{\R}{\mathbb R}
\DeclareMathOperator{\rank}{rank}
\DeclareMathOperator{\supp}{supp}
\DeclareMathOperator{\col}{colsp}

\newtheorem{theorem}{Theorem}[section]
\newtheorem{lemma}[theorem]{Lemma}
\newtheorem{proposition}[theorem]{Proposition}

\begin{document}	
\title{Explicit Reconstruction of Graphs from \\ Walk Matrices of Corank Two}
\author{Alexander Farrugia \\ Department of Mathematics, Junior College \\ University of Malta, Malta \\ \texttt{alex.farrugia@um.edu.mt}}
\date{}
\maketitle

\begin{abstract}
The walk matrix of an adjacency matrix $\bb{A}$ of a simple graph on $n$ vertices is the $n\times n$ matrix $\bb{W}$ with columns $\bb{j}$, $\bb{A}\bb{j}$, $\bb{A}^2\bb{j}$, \ldots, $\bb{A}^{n-1}\bb{j}$, where $\bb{j}$ is the vector of all ones. We give explicit formulae for all adjacency matrices having a given walk matrix $\bb{W}$ of corank two. Each such adjacency matrix is expressed in terms of the sum of a matrix determined by $\bb{W}$ and a linear combination of three symmetric matrices constructed from some basis of $\ker(\bb{W}\trans)$. Since any adjacency matrix has zero diagonal, a linear system in three unknowns is yielded whose rank is independent of the chosen basis for $\ker(\bb{W}\trans)$. We show that when this system has full rank, it determines a unique adjacency matrix having walk matrix $\bb{W}$. Moreover, we prove that the system has rank two if and only if $\ker(\bb{W}\trans)$ has a basis with disjoint supports. In such a case, the reconstruction reduces to a test of two explicit candidates. Using the pattern of repeated rows of $\bb{W}$, we classify the reconstructions into nine cases and describe their graph structure. From this classification, we deduce that two distinct adjacency matrices with the same walk matrix of corank two represent isomorphic graphs if and only if the walk matrix has a repeated row. As a consequence, any two nonisomorphic graphs having the same walk matrix of corank two are asymmetric.
\end{abstract}

\section{Introduction}
Let $G$ be a simple graph of order $n$ with adjacency matrix $\bb{A}$, and let $\bb{j}$ denote the all-ones column vector of length $n$. The walk matrix of $\bb{A}$ (or of $G$), first defined in \cite{cvet}, is
\[\bb{W}=\bb{W}(\bb{A})=\bb{W}(G)=\begin{pmatrix}\bb{j} & \bb{A}\bb{j} & \bb{A}^2\bb{j} & \cdots & \bb{A}^{n-1}\bb{j}\end{pmatrix}.\]
For each nonnegative integer $k$, the $\nth{i}$ entry of $\bb{A}^k\bb{j}$ counts the walks of length $k$ starting from vertex $i$. Thus, the walk matrix contains information about walks of different lengths for each vertex. A natural question is whether this information determines the adjacency matrix and, when it does not, how all compatible adjacency matrices may be recovered.

Throughout this paper, the rows of $\bb{W}$ correspond to a fixed labelled vertex set. We distinguish between uniqueness of the adjacency matrix and uniqueness of the graph up to isomorphism. Different adjacency matrices may have the same walk matrix even when the corresponding graphs are isomorphic. Our aim is to reconstruct every adjacency matrix compatible with the given row ordering and to determine when the resulting graphs are isomorphic and when they are not.

The relation between walk counts and graph structure has a substantial history. Powers and Sulaiman \cite{powersulaiman} studied the walk partition, whose cells consist of vertices having the same walk counts, and its relation to equitable partitions. Liu and Siemons \cite{liusiemons} showed that the walk matrix determines the action of the adjacency matrix on its column space. They proved that the adjacency matrix is uniquely determined when $\bb{W}$ has rank $n$ or ${n-1}$, and that there are at most two adjacency matrices having a walk matrix of rank $n-2$. Their example on eight vertices shows that two distinct adjacency matrices can occur when $\bb{W}$ has rank $n-2$. The graphs in that example are isomorphic, and Liu and Siemons conjectured that this would be true for every such pair. Lv, Liu, Wang and Wang \cite{lvliuwangwang} disproved the conjecture with a pair of nonisomorphic graphs on ten vertices.

In the very recent preprint \cite{zhuyue}, Zhu and Yue characterized the ambiguity at corank two (rank $n-2$) by showing that two distinct labelled graphs have the same walk matrix exactly when they are related by reciprocal Wang--Qiu--Hu switching \cite{wangqiuhu}. In this case, the difference of their adjacency matrices is $\bb{u}\bb{v}\trans+\bb{v}\bb{u}\trans$ for a disjointly supported basis $\{\bb{u},\bb{v}\}$ of the nullspace of $\bb{W}\trans$ with entries in $\{0, \pm1\}$. They also proved that a nonisomorphic pair cannot have order smaller than ten, and constructed connected examples at every order $n\geq 10$ \cite[Theorem 1.2]{zhuyue}.

In this work, we start from the walk matrix $\bb{W}$ of rank $n-2$ as input and recover every adjacency matrix that has walk matrix $\bb{W}$. By Liu and Siemons' work, for each such $\bb{W}$, there are either one or two such adjacency matrices. Starting from their $\bb{W}$-restriction $\bb{A}_W$, we use the fact that adjacency matrices have zero diagonal to determine whether the remaining reconstruction problem has a free coefficient. We then organize the explicit formulae into nine classes: A, B1, B2, C1, C2a, C2b, D1, D2a and D2b, according to the repeated rows of $\bb{W}$ and the outcome of the reconstruction. This classification identifies which walk matrices admit two labelled reconstructions and shows exactly when they are isomorphic.

The paper is organized as follows. Section 2 establishes the notation and preliminary results. Section 3 provides the general reconstruction procedure from any walk matrix of corank two. In subsequent sections, we tackle different cases according to the pattern of identical rows in $\bb{W}$. Section 4 gives the reconstruction formulae for Classes A, B1 and B2, Section 5 treats Classes C1, C2a and C2b, and Section 6 considers Classes D1, D2a and D2b. The distinction between having a unique graph reconstructed from $\bb{W}$ and having two nonisomorphic graphs with the same $\bb{W}$ is treated in Section 6 as well. Section 7 concludes with the structural consequences of the classification and its relation to existing work.

\section{Preliminaries}
All graphs are finite, simple and undirected. The labelled vertex set is $\{1,2,\ldots,n\}$. We write $\bb{e}_i$ for the $\nth{i}$ standard basis vector and $\bb{I}$ for the identity matrix. The $\nth{ij}$ entry of a matrix $\bb{M}$ is denoted by $[\bb{M}]_{ij}$; in a similar vein, $[\bb{v}]_i$ is the $\nth{i}$ entry of vector $\bb{v}$. For a vector $\bb{x}$, its support is $\supp(\bb{x})=\{i:[\bb{x}]_i\ne 0\}$. A matrix is an adjacency matrix if it is symmetric, has zero diagonal and has off-diagonal binary entries, that is, all its off-diagonal entries are in $\{0,1\}$.

The rank of a matrix $\bb{M}$ is denoted by $\rank(\bb{M})$ in this paper. The corank is the dimension of the left nullspace of a matrix. We shall be dealing explicitly with bases for the nullspace of $\bb{W}\trans$, denoted by $\ker(\bb{W}\trans)$, here. The corank of $\bb{W}$ is thus $n-\rank(\bb{W})=\dim\ker(\bb{W}\trans)$.

Unless otherwise stated, $\bb{W}$ is the walk matrix of at least one graph and $\rank(\bb{W})=n-2$. Occasionally, we write the columns of $\bb{W}$ as $\bb{w}_0,\ldots,\bb{w}_{n-1}$; thus, $\bb{w}_k=\bb{A}^k\bb{j}$ for all $k\in\{0,\ldots,n-1\}$. The column space of $\bb{W}$, written $\col(\bb{W})$, and the nullspace of $\bb{W}\trans$ are orthogonal complements and are both $\bb{A}$-invariant (see \cite[Theorem 2.4]{rowlinson}). In particular,
\[\R^n=\col(\bb{W})\oplus\ker(\bb{W}\trans),\quad\dim\ker(\bb{W}\trans)=2.\]
An eigenvalue is main if its eigenspace is not orthogonal to $\bb{j}$. In \cite[Theorem 4]{powersulaiman} and \cite[Theorem 2.1]{hagos}, it was established that $\rank(\bb{W})$ is equal to the number of distinct main eigenvalues of a graph.  Rowlinson \cite{rowlinson} surveyed the connections between main eigenvalues, main angles and graph structure.

The restriction of $\bb{A}$ to $\ker(\bb{W}\trans)$ is symmetric and thus has an orthogonal eigenbasis. We do not assume that its two eigenvalues are distinct, or that they differ from all main eigenvalues.
	
The first $n-2$ columns of $\bb{W}$ are linearly independent \cite[Proposition 2.2]{rowlinson}. We set
\[\bb{X}=\begin{pmatrix}\bb{w}_0 & \bb{w}_1 & \cdots & \bb{w}_{n-3}\end{pmatrix},\quad \bb{Y}=\begin{pmatrix}\bb{w}_1 & \bb{w}_2 & \cdots & \bb{w}_{n-2}\end{pmatrix}.\]
Following Liu and Siemons \cite[Equation 20]{liusiemons}, we define the $\bb{W}$-restriction of $\bb{A}$ by
\begin{equation}
\bb{A}_W=\bb{Y}(\bb{X}\trans\bb{X})^{-1}\bb{X}\trans. \label{eqn:AW}
\end{equation}
Clearly $\bb{A}_W$ is determined by $\bb{W}$. The operator $\bb{A}_W$ agrees with $\bb{A}$ on $\col(\bb{W})$ and is zero on $\ker(\bb{W}\trans)$. Equivalently, since $\bb{A}\bb{X}=\bb{Y}$, $\bb{A}_W$ can  be written as $\bb{A}\bb{P}_W$, where $\bb{P}_W$ is $\bb{X}(\bb{X}\trans\bb{X})^{-1}\bb{X}\trans$, the orthogonal projector onto $\col(\bb{W})$.

Let $\bb{x}\in\R^n$. Then $\bb{x}=\bb{y}+\bb{z}$ where $\bb{y}\in\col(\bb{W})$ and $\bb{z}\in\ker(\bb{W}\trans)$. Since $\bb{P}_W\bb{x}=\bb{y}$, $\bb{A}\bb{P}_W\bb{x}=\bb{A}\bb{y}$. Moreover, since both $\col(\bb{W})$ and $\ker(\bb{W}\trans)$ are $\bb{A}$-invariant, $\bb{A}\bb{y}\in\col(\bb{W})$ and $\bb{A}\bb{z}\in\ker(\bb{W}\trans)$. Hence  $\bb{P}_W\bb{A}\bb{x}=\bb{P}_W(\bb{A}\bb{y}+\bb{A}\bb{z})=\bb{A}\bb{y}$. Consequently $\bb{A}\bb{P}_W\bb{x}=\bb{P}_W\bb{A}\bb{x}$ for all $\bb{x}\in\R^n$, so $\bb{A}$ and $\bb{P}_W$ commute. Thus
\[(\bb{A}_W)\trans=(\bb{A}\bb{P}_W)\trans=(\bb{P}_W)\trans\bb{A}\trans=\bb{P}_W\bb{A}=\bb{A}\bb{P}_W=\bb{A}_W\]
so $\bb{A}_W$ is a symmetric matrix, as mentioned in \cite[Proposition 5.4]{liusiemons}.

\section{The Reconstruction Procedure}
We begin our reconstruction method by the following proposition, which is a reformulation of \cite[Theorem 5.3]{liusiemons} but using an arbitrary basis for $\ker(\bb{W}\trans)$, rather than a basis consisting of orthonormal non-main eigenvectors of $\bb{A}$. We shall be using such an arbitrary basis for $\ker(\bb{W}\trans)$ in this work. Since this result is key to our work, we present a full proof of it here.

\begin{proposition}\label{prop:param}
Let $\bb{W}$ be the walk matrix of a graph, with $\rank(\bb{W})$ equal to $n-2$, and let the columns of $\bb{U}=\begin{pmatrix}\bb{u} & \bb{v}\end{pmatrix}$ form a basis of $\ker(\bb{W}\trans)$. The matrix $\bb{A}$ is an adjacency matrix with walk matrix $\bb{W}$ if and only if $\bb{A}$ has zero diagonal, has binary off-diagonal entries and is of the form
\begin{equation}
\bb{A}_W+\alpha\,\bb{u}\bb{u}\trans+\beta\,\bb{v}\bb{v}\trans+\gamma(\bb{u}\bb{v}\trans+\bb{v}\bb{u}\trans). \label{eqn:param}
\end{equation}
\end{proposition}
\begin{proof}
Let $\bb{A}^\prime$ be any symmetric matrix with zero diagonal and binary off-diagonal entries whose walk matrix is the same as $\bb{W}$. Then $\bb{A}^\prime$ agrees with $\bb{A}$ on $\col(\bb{W})$, so $\bb{A}^\prime$ agrees with $\bb{A}_W$ on $\col(\bb{W})$ too. Thus, the matrix $\bb{A}^\star=\bb{A}^\prime-\bb{A}_W$ is symmetric and its range lies in $\ker(\bb{W}\trans)$. Consider the orthogonal projector $\bb{P}_U=\bb{U}(\bb{U}\trans\bb{U})^{-1}\bb{U}\trans$ onto $\ker(\bb{W}\trans)$. Then  $\bb{P}_U\bb{A}^\star=\bb{A}^\star$. Moreover, ${(\bb{P}_U\bb{A}^\star)\trans=(\bb{A}^\star)\trans(\bb{P}_U)\trans=\bb{A}^\star\bb{P}_U=\bb{A}^\star}$, so $\bb{A}^\star$ and $\bb{P}_U$ commute. Thus $\bb{A}^\star=\bb{P}_U\bb{A}^\star\bb{P}_U$, which is also equal to $\left(\bb{U}(\bb{U}\trans\bb{U})^{-1}\bb{U}\trans\right)\!\bb{A}^\star\!\left(\bb{U}(\bb{U}\trans\bb{U})^{-1}\bb{U}\trans\right)$. This means that $\bb{A}^\star=\bb{U}\bb{B}\bb{U}\trans$, where $\bb{B}$ is the matrix $(\bb{U}\trans\bb{U})^{-1}\bb{U}\trans\bb{A}^\star\bb{U}(\bb{U}\trans\bb{U})^{-1}$. Note that if $\bb{U}\bb{B}\bb{U}\trans=\bb{U}\bb{B}^\prime\bb{U}\trans$ for some other compatible matrix $\bb{B}^\prime$, then by premultiplying both sides by $\bb{U}\trans$, postmultiplying both sides by $\bb{U}$ and cancelling the invertible matrix $\bb{U}\trans\bb{U}$ on both sides, we obtain $\bb{B}=\bb{B}^\prime$, so $\bb{B}$ is a unique $2\times 2$ symmetric matrix $\begin{pmatrix}\alpha & \gamma \\ \gamma & \beta\end{pmatrix}$. Consequently, the matrix $\bb{A}^\prime-\bb{A}_W=\begin{pmatrix}\bb{u} & \bb{v}\end{pmatrix}\begin{pmatrix}\alpha & \gamma \\ \gamma & \beta\end{pmatrix}\begin{pmatrix}\bb{u}\trans \\ \bb{v}\trans\end{pmatrix}$, yielding \eqref{eqn:param}.

Conversely, suppose $\bb{A}^\prime$ is of the form \eqref{eqn:param}. Again $\bb{A}^\prime$ agrees with $\bb{A}$ on $\col(\bb{W})$. Since $\col(\bb{W})$ is $\bb{A}$-invariant, $\bb{A}^k\bb{j}\in\col(\bb{W})$ for all nonnegative integers $k$. We now prove by induction that $(\bb{A}^\prime)^k\bb{j}=\bb{A}^k\bb{j}$ for any nonnegative integer $k$. The base case $k=0$ is obviously true. Suppose $(\bb{A}^\prime)^q\bb{j}=\bb{A}^q\bb{j}$ for some nonnegative integer $q$. Then \[(\bb{A}^\prime)^{q+1}\bb{j}=(\bb{A}^\prime)(\bb{A}^\prime)^q\bb{j}=\bb{A}^\prime(\bb{A}^q\bb{j})=\bb{A}(\bb{A}^q\bb{j})=\bb{A}^{q+1}\bb{j}.\]
Hence the walk matrix of $\bb{A}^\prime$ is $\bb{W}$. If, in addition, $\bb{A}^\prime$ has zero diagonal and binary off-diagonal entries, then it is an adjacency matrix with walk matrix $\bb{W}$.
\end{proof}

Any adjacency matrix $\bb{A}$ has zero diagonal entries. By taking \eqref{eqn:param}, premultiplying it by $\bb{e}_r\trans$, postmultiplying it by $\bb{e}_r$ and equating it to zero, we obtain, for all $r\in\{1,2,\ldots,n\}$:
\begin{equation}
\alpha([\bb{u}]_r)^2+\beta([\bb{v}]_r)^2+2\gamma[\bb{u}]_r[\bb{v}]_r=-[\bb{A}_W]_{rr}. \label{eqn:diag}
\end{equation}
These linear equations in $\alpha,\beta,\gamma$, followed by the off-diagonal binary conditions, form the crux of the reconstruction formulae. We emphasize that the basis $\{\bb{u},\bb{v}\}$ of $\ker(\bb{W}\trans)$ need not be orthonormal; the coefficients in \eqref{eqn:param} and \eqref{eqn:diag} always refer to the basis in consideration.

By writing down all the $n$ equations emerging from \eqref{eqn:diag} into one matrix equation, we get
\begin{equation}
\begin{pmatrix}([\bb{u}]_1)^2 & ([\bb{v}]_1)^2 & 2\,[\bb{u}]_1[\bb{v}]_1 \\ ([\bb{u}]_2)^2 & ([\bb{v}]_2)^2 & 2\,[\bb{u}]_2[\bb{v}]_2 \\ \vdots & \vdots & \vdots \\ ([\bb{u}]_n)^2 & ([\bb{v}]_n)^2 & 2\,[\bb{u}]_n[\bb{v}]_n\end{pmatrix}\begin{pmatrix}\alpha \\ \beta \\ \gamma\end{pmatrix}=-\begin{pmatrix}[\bb{A}_W]_{11} \\ [\bb{A}_W]_{22} \\ \vdots \\ [\bb{A}_W]_{nn}\end{pmatrix}. \label{eqn:diagall}
\end{equation}
We define the $n\times 3$ matrix
\begin{equation}
\bb{L}=\begin{pmatrix}([\bb{u}]_1)^2 & ([\bb{v}]_1)^2 & 2\,[\bb{u}]_1[\bb{v}]_1 \\ ([\bb{u}]_2)^2 & ([\bb{v}]_2)^2 & 2\,[\bb{u}]_2[\bb{v}]_2 \\ \vdots & \vdots & \vdots \\ ([\bb{u}]_n)^2 & ([\bb{v}]_n)^2 & 2\,[\bb{u}]_n[\bb{v}]_n\end{pmatrix}. \label{eqn:L}
\end{equation}	
In other words, $\bb{L}$ is the leftmost matrix of \eqref{eqn:diagall}. If the right hand side of \eqref{eqn:diagall} is $\bb{a}$ and $\bb{L}$ has full column rank, then $\alpha$, $\beta$ and $\gamma$ can be deduced uniquely; indeed,
\[\begin{pmatrix}\alpha \\ \beta \\ \gamma\end{pmatrix}=(\bb{L}\trans\bb{L})^{-1}\bb{L}\trans\bb{a}.\]
Hence if $\rank(\bb{L})=3$, then there is one unique adjacency matrix with walk matrix $\bb{W}$, which is $\bb{A}=\bb{A}_W+\alpha\,\bb{u}\bb{u}\trans+\beta\,\bb{v}\bb{v}\trans+\gamma(\bb{u}\bb{v}\trans+\bb{v}\bb{u}\trans)$ by Proposition \ref{prop:param}.

The rank of $\bb{L}$ may seem to depend on the choice of basis for $\ker(\bb{W}\trans)$. The next lemma shows that this is not the case.

\begin{lemma} \label{lem:rankLsame}
Let $\{\bb{u},\bb{v}\}$ be a basis for $\ker(\bb{W}\trans)$ and let $\bb{L}$ be as in \eqref{eqn:L}. The rank of $\bb{L}$ is the same, no matter which basis for $\ker(\bb{W}\trans)$ is used to construct it.
\end{lemma}
\begin{proof}
Let $\{\bb{u}^\prime,\bb{v}^\prime\}$ be another basis for $\ker(\bb{W}\trans)$ such that $\bb{u}^\prime=a\bb{u}+b\bb{v}$, $\bb{v}^\prime=c\bb{u}+d\bb{v}$ and $ad\ne bc$. We have, for all $k\in\{1,2,\ldots,n\}$:
\begin{align*}
([\bb{u}^\prime]_k)^2 &= a^2([\bb{u}]_k)^2+b^2([\bb{v}]_k)^2+ab(2[\bb{u}]_k[\bb{v}]_k); \\
([\bb{v}^\prime]_k)^2 &= c^2([\bb{u}]_k)^2+d^2([\bb{v}]_k)^2+cd(2[\bb{u}]_k[\bb{v}]_k);
		\\
2[\bb{u}^\prime]_k[\bb{v}^\prime]_k &= 2ac([\bb{u}]_k)^2+2bd([\bb{v}]_k)^2+(ad+bc)(2[\bb{u}]_k[\bb{v}]_k).
\end{align*}
Let $\bb{L}^\prime$ be the matrix akin to \eqref{eqn:L} arising from the basis $\{\bb{u}^\prime,\bb{v}^\prime\}$. From the above three equations, each column of $\bb{L}^\prime$ is a linear combination of the columns of $\bb{L}$, so $\col(\bb{L}^\prime)\subseteq\col(\bb{L})$. This basis change is invertible, so the opposite inclusion also holds. Thus $\rank(\bb{L})=\rank(\bb{L}^\prime)$.
\end{proof}

Now let $\bb{U}=\begin{pmatrix}\bb{u} & \bb{v}\end{pmatrix}$ and let $\bb{V}$ be a $2\times 2$ matrix formed by any two linearly independent rows $p$ and $q$ of $\bb{U}$. In the matrix $\bb{U}\bb{V}^{-1}$, these same two rows are $\begin{pmatrix}1 & 0\end{pmatrix}$ and $\begin{pmatrix}0 & 1\end{pmatrix}$. Thus, let $\bb{u}^\prime$ and $\bb{v}^\prime$ be the columns of $\bb{U}\bb{V}^{-1}$, and let $\{\bb{u}^\prime,\bb{v}^\prime\}$ be a new basis for $\ker(\bb{W}\trans)$. With respect to this new basis, the $\nth{p}$ row of $\bb{L}$ will become $\begin{pmatrix}1 & 0 & 0\end{pmatrix}$ and the $\nth{q}$ row of $\bb{L}$ will become $\begin{pmatrix}0 & 1 & 0\end{pmatrix}$. Hence $\rank(\bb{L})\geq 2$.

Let the three columns of $\bb{L}$ (under the basis $\{\bb{u}^\prime,\bb{v}^\prime\}$) be $\bb{b},\bb{c},\bb{d}$. Clearly $\bb{b}$ and $\bb{c}$ are linearly independent, since their entries at rows $p$ and $q$ form $\bb{I}_{2\times 2}$. If $\rank(\bb{L})=2$, then $\bb{d}=r\bb{b}+s\bb{c}$ for some scalars $r,s$. But from row $p$, we obtain $r=0$, and from row $q$, we obtain $s=0$. Hence $\bb{d}=\bb{0}$. Conversely, if $\bb{d}=\bb{0}$, then clearly $\rank(\bb{L})=2$. However, $[\bb{d}]_k=2[\bb{u}^\prime]_k[\bb{v}^\prime]_k$ for all $k\in\{1,2,\ldots,n\}$, so $\bb{d}=\bb{0}$ if and only if $\{\bb{u}^\prime,\bb{v}^\prime\}$ is a basis for $\ker(\bb{W}\trans)$ with disjoint supports. By Lemma \ref{lem:rankLsame}, altering the basis for $\ker(\bb{W}\trans)$ does not alter the rank of $\bb{L}$. We have just proved that if $\rank(\bb{L})=2$, then we can always find a basis for $\ker(\bb{W}\trans)$ with disjoint supports. On the other hand, if $\rank(\bb{L})=3$, then the basis for $\ker(\bb{W}\trans)$ cannot have disjoint support, otherwise the third column of $\bb{L}$ would be zero and then $\rank(\bb{L})<3$. Nor can it be changed into one with disjoint support, otherwise $\rank(\bb{L})=2$.

Combining the previous two paragraphs, we deduce the following important result.
\begin{proposition} \label{prop:rankL}
Let $\{\bb{u},\bb{v}\}$ be a basis for $\ker(\bb{W}\trans)$ and let $\bb{L}$ be as in \eqref{eqn:L}. Then $\rank(\bb{L})\in\{2,3\}$. Moreover, $\rank(\bb{L})=2$ if and only if $\ker(\bb{W}\trans)$ has a basis with disjoint supports.
\end{proposition}

\subsection{The Possibility of Two Reconstructions}
The following criterion tells us exactly when a walk matrix of corank two has either one or two compatible adjacency matrices. The reference \cite{zhuyue} shows that whenever two distinct graphs have the same walk matrix $\bb{W}$, $\ker(\bb{W}\trans)$ has a basis with disjoint supports. Our next theorem deduces the same result, presenting an explicit algebraic criterion for reconstructing graphs from their walk matrix having rank $n-2$. If the matrix $\bb{L}$ of \eqref{eqn:L} has rank three, then the zero diagonal equations determine all three coefficients uniquely. If $\bb{L}$ has rank two, a disjointly supported basis reduces the remaining reconstruction problem to testing two candidate values for the remaining coefficient $\gamma$.

\begin{theorem} \label{thm:criterion}
Let $\bb{W}$ be the walk matrix of a graph, with $\rank(\bb{W})$ equal to $n-2$. If $\ker(\bb{W}\trans)$ has no basis with disjoint supports, then there is a unique adjacency matrix having walk matrix $\bb{W}$. If $\ker(\bb{W}\trans)$ has a basis $\{\bb{u},\bb{v}\}$ with disjoint supports, then the zero-diagonal equations \eqref{eqn:diag} determine $\alpha$ and $\beta$ uniquely, and any adjacency matrix having walk matrix $\bb{W}$ is one of the two candidate matrices having the form
\[\bb{A}_t=\bb{C}+t\,\bb{S},\textrm{ where }\bb{C}=\bb{A}_W+\alpha\,\bb{u}\bb{u}\trans+\beta\,\bb{v}\bb{v}\trans\textrm{ and } \bb{S}=\bb{u}\bb{v}\trans+\bb{v}\bb{u}\trans\]
where $t$ is either equal to $t_1=-\dfrac{[\bb{C}]_{ij}}{[\bb{u}]_i[\bb{v}]_j}$ or to $t_2=\dfrac{1-[\bb{C}]_{ij}}{[\bb{u}]_i[\bb{v}]_j}$ for some chosen $i\in\supp(u)$ and $j\in\supp(v)$. Moreover, $\bb{A}_{t_1}$ and $\bb{A}_{t_2}$ are both adjacency matrices having the same walk matrix $\bb{W}$ if and only if both have binary off-diagonal entries.
\end{theorem}
\begin{proof}
If $\ker(\bb{W}\trans)$ has no basis with disjoint supports, then by Proposition \ref{prop:rankL}, the matrix $\bb{L}$ of \eqref{eqn:L} has full rank, so $\alpha$, $\beta$ and $\gamma$ can be deduced uniquely from \eqref{eqn:diagall}, which reconstructs $\bb{A}$ uniquely.

Now suppose $\{\bb{u},\bb{v}\}$ is a basis for $\ker(\bb{W}\trans)$ with disjoint supports. Quoting \eqref{eqn:diag}, $\alpha([\bb{u}]_k)^2+\beta([\bb{v}]_k)^2=-[\bb{A}_W]_{kk}$ for all $k\in\{1,2,\ldots,n\}$, since $[\bb{u}]_k[\bb{v}]_k=0$ for all $k$. If we choose $p\in\supp(u)$ and $q\in\supp(v)$, we obtain $\alpha=-\dfrac{[\bb{A}_W]_{pp}}{([\bb{u}]_p)^2}$ and $\beta=-\dfrac{[\bb{A}_W]_{qq}}{([\bb{v}]_q)^2}$. Thus $\alpha$ and $\beta$ are uniquely determined. These values of $\alpha$ and $\beta$ satisfy all the diagonal equations, because at least one adjacency matrix having walk matrix $\bb{W}$ exists.

Now let $\bb{C}=\bb{A}_W+\alpha\,\bb{u}\bb{u}\trans+\beta\,\bb{v}\bb{v}\trans$ and let $\bb{S}=\bb{u}\bb{v}\trans+\bb{v}\bb{u}\trans$. Every adjacency matrix with walk matrix $\bb{W}$ must consequently have the form $\bb{A}_t=\bb{C}+t\,\bb{S}$, where only the parameter $t$ is yet to be determined. Since $[\bb{u}]_q=[\bb{v}]_p=0$ and $[\bb{u}]_p[\bb{v}]_q\ne 0$, $[\bb{A}_t]_{pq}=[\bb{C}]_{pq}+t\,[\bb{u}]_p[\bb{v}]_q$.
But ${[\bb{A}_t]_{pq}\in\{0,1\}}$, so $t\in\left\{-\dfrac{[\bb{C}]_{pq}}{[\bb{u}]_p[\bb{v}]_q},
\dfrac{1-[\bb{C}]_{pq}}{[\bb{u}]_p[\bb{v}]_q}\right\}$.

These two values of $t$ are distinct. Both matrices $\bb{A}_t$ with $t$ equal to either of these two values are symmetric and have zero diagonal, so, by Proposition \ref{prop:param}, each is an adjacency matrix if and only if all its off-diagonal entries are in $\{0,1\}$. Thus, there are two adjacency matrices having the same walk matrix $\bb{W}$ if and only if both have binary off-diagonal entries.
\end{proof}
	
Hence, a basis for $\ker(\bb{W}\trans)$ with disjoint supports is necessary, but not sufficient, to have two adjacency matrices with the same walk matrix. For this to happen, the binary off-diagonal entries condition must also be satisfied.

\subsection{Graph Structure and Classes A, B, C and D}
A permutation matrix $\bb{Q}$ represents an isomorphism of two graphs with adjacency matrices $\bb{A}$ and $\bb{A}^\prime$ if and only if $\bb{Q}\bb{A}\bb{Q}\trans=\bb{A}^\prime$ \cite[p. 459]{rowlinson}. By \cite[Lemma 6.2]{liusiemons} (see also \cite{godsil}), if, additionally, both $\bb{A}$ and $\bb{A}^\prime$ have walk matrix $\bb{W}$, then $\bb{Q}\bb{W}=\bb{W}$. Hence every isomorphism between two reconstructions with walk matrix $\bb{W}$ permutes vertices only within cells of the walk partition. If the rows of $\bb{W}$ are pairwise distinct, then $\bb{Q}=\bb{I}$, and hence $\bb{A}^\prime=\bb{A}$ and $\bb{Q}$ would be a permutation representing an automorphism. Consequently, when all the rows of $\bb{W}$ are distinct, every graph having walk matrix $\bb{W}$ is asymmetric \cite[Corollary, p.~149]{powersulaiman}, and any two distinct graphs with walk matrix $\bb{W}$ cannot be isomorphic.

The $\nth{i}$ and $\nth{j}$ rows of $\bb{W}$ are identical if and only if $\bb{W}\trans(\bb{e}_i-\bb{e}_j)=\bb{0}$. If $\bb{W}$ has $s$ groups of repeated rows, each of size $m_1,\ldots,m_s$, then they yield $\sum_{j=1}^s(m_j-1)$ independent vectors in $\ker(\bb{W}\trans)$. Since ${\dim\ker(\bb{W}\trans)=2}$ in our case, this sum is at most two, giving rise to exactly four possibilities: exactly three mutually identical rows, exactly two distinct pairs of identical rows, exactly one pair of identical rows, or no repeated rows. Whenever a graph has a walk matrix satisfying any one of the aforementioned four possibilities, then we say that the graph is in, respectively, Class A, Class B, Class C or Class D.

Two distinct vertices $i$ and $j$ are duplicates if they have the same neighbours. Moreover, they are coduplicates if they are adjacent and would have the same neighbours if they weren't adjacent. It is known (see, for example, \cite[Lemma 2.9]{hermie}) that $i$ and $j$ are duplicates or coduplicates if and only if $\bb{e}_i-\bb{e}_j$ is an eigenvector of $\bb{A}$.

\section{Reconstruction of Classes A and B}
We are now sufficiently prepared to start reconstructing the possible adjacency matrices having a given walk matrix $\bb{W}$ of rank $n-2$. We start with Classes A and B, which have an explicit basis for $\ker(\bb{W}\trans)$.

\subsection{Reconstruction of Class A}
Suppose $\bb{W}$ has three identical rows $i$, $j$, $k$, and no other identical row, so that $G$ is in Class A. The vectors $\bb{e}_i-\bb{e}_j$ and $\bb{e}_i-\bb{e}_k$ are clearly linearly independent vectors in $\ker(\bb{W}\trans)$, and since $\dim\ker(\bb{W}\trans)=2$, they span $\ker(\bb{W}\trans)$. Thus $\ker(\bb{W}\trans)=\{\bb{x}\mid\supp(x)\subseteq\{i,j,k\}, [\bb{x}]_i+[\bb{x}]_j+[\bb{x}]_k=0\}$. Since every nonzero vector in this space has at least two nonzero coordinates, any two nonzero vectors have intersecting supports, and thus $\ker(\bb{W}\trans)$ has no basis with disjoint supports. By Theorem \ref{thm:criterion}, there is a unique adjacency matrix $\bb{A}$ with walk matrix $\bb{W}$.

We substitute $r=i$, $r=j$ and $r=k$ in \eqref{eqn:diag}, assigning $\bb{u}=\bb{e}_i-\bb{e}_j$ and $\bb{v}=\bb{e}_i-\bb{e}_k$ in that equation, to obtain:
\[\alpha(1)^2+\beta(1)^2+2\gamma(1)(1)=-[\bb{A}_W]_{ii};\;\alpha(-1)^2=-[\bb{A}_W]_{jj};\;\beta(-1)^2=-[\bb{A}_W]_{kk}.\]
Since the operator $\bb{A}_W$ is zero on $\ker(\bb{W}\trans)$, $\bb{A}_W(\bb{e}_i-\bb{e}_j)$ and $\bb{A}_W(\bb{e}_i-\bb{e}_k)$ are both $\bb{0}$, so $\bb{A}_W$ has identical $\nth{i}$, $\nth{j}$ and $\nth{k}$ columns. But $\bb{A}_W$ is symmetric, so the rows in $\bb{A}_W$ indexed by $i$, $j$ and $k$ are also identical. Hence
\[\alpha+\beta+2\gamma=\alpha=\beta=-[\bb{A}_W]_{ii}=-[\bb{A}_W]_{jj}=-[\bb{A}_W]_{kk}.\]
And thus
\[\alpha=\beta=-[\bb{A}_W]_{ii};\quad\gamma=\tfrac12[\bb{A}_W]_{ii}.\]
Hence, by Proposition \ref{prop:param},
\[\bb{A}=\bb{A}_W-[\bb{A}_W]_{ii}\bb{R}\]
where $\bb{R}$ is the $n\times n$ matrix whose principal submatrix indexed by $i$, $j$, $k$ is $\begin{pmatrix} 1 & -\frac12 & -\frac12 \\ -\frac12 & 1 & -\frac12 \\ -\frac12 & -\frac12 & 1\end{pmatrix}$ and the rest of its entries are zeros.

In fact, we can say more. Since $\ker(\bb{W}\trans)$ is $\bb{A}$-invariant, $\bb{A}(\bb{e}_i-\bb{e}_j)$ and $\bb{A}(\bb{e}_i-\bb{e}_k)$ are both in $\ker(\bb{W}\trans)$, so they both have zero entries outside those indexed by $i$, $j$ and $k$. Hence $[\bb{A}]_{i\ell}-[\bb{A}]_{j\ell}=[\bb{A}]_{i\ell}-[\bb{A}]_{k\ell}=0$ for any $\ell\notin\{i,j,k\}$, implying that $[\bb{A}]_{i\ell}=[\bb{A}]_{j\ell}=[\bb{A}]_{k\ell}$ for any such $\ell$. Moreover, since the three rows $i$, $j$, $k$ are identical in $\bb{W}$, the entries $[\bb{A}\bb{j}]_i$, $[\bb{A}\bb{j}]_j$, $[\bb{A}\bb{j}]_k$ are equal, so the vertices indexed by $i$, $j$, $k$ have the same degree. Therefore, the three vertices have equal degrees within the induced subgraph on $\{i,j,k\}$, so they are either mutual duplicates or mutual coduplicates. We deduce that $\bb{A}\bb{x}=\lambda\bb{x}$ for all $\bb{x}\in\ker(\bb{W}\trans)$, where $\lambda=0$ or $\lambda=-1$ depending on whether $i$, $j$, $k$ are duplicates or coduplicates respectively. Hence $\bb{A}=\bb{A}_W+\lambda\bb{K}$, where $\lambda\in\{0,-1\}$ and $\bb{K}$ is the orthogonal projector matrix onto the span of $\{\bb{e}_i-\bb{e}_j,\bb{e}_i-\bb{e}_k\}$, which is the matrix whose principal submatrix indexed by $i$, $j$, $k$ is $\begin{pmatrix} \frac23 & -\frac13 & -\frac13 \\ -\frac13 & \frac23 & -\frac13 \\ -\frac13 & -\frac13 & \frac23\end{pmatrix}$ and the rest of its entries are zeros. Comparing this result with the previous one, we infer that
\[[\bb{A}_W]_{ii}=[\bb{A}_W]_{jj}=[\bb{A}_W]_{kk}=\begin{cases}0, & \textrm{if }i, j, k \textrm{ are duplicates}; \\ \frac23, & \textrm{if } i, j, k \textrm{ are coduplicates}.\end{cases}\]
We then have the following result.

\begin{theorem}[Class A Reconstruction]
Let $\bb{W}$ be the walk matrix of a graph, with $\rank(\bb{W})=n-2$, whose $\nth{i}$, $\nth{j}$ and $\nth{k}$ rows are identical. Then there is a unique adjacency matrix $\bb{A}$ whose walk matrix is $\bb{W}$, and the graph whose adjacency matrix is $\bb{A}$ is in Class A. Indeed,
\[\bb{A}=\begin{cases}\bb{A}_W, & \textrm{if }[\bb{A}_W]_{ii}=[\bb{A}_W]_{jj}=[\bb{A}_W]_{kk}=0; \\ \bb{A}_W-\bb{K}, & \textrm{if }[\bb{A}_W]_{ii}=[\bb{A}_W]_{jj}=[\bb{A}_W]_{kk}=\frac23\end{cases}\]
where $\bb{K}$ is the matrix whose principal submatrix indexed by $i$, $j$, $k$ is $\begin{pmatrix} \frac23 & -\frac13 & -\frac13 \\ -\frac13 & \frac23 & -\frac13 \\ -\frac13 & -\frac13 & \frac23\end{pmatrix}$ and the rest of its entries are zeros. Moreover, the vertices labeled $i$, $j$, $k$ are mutual duplicates or mutual coduplicates depending on whether $\bb{A}=\bb{A}_W$ or $\bb{A}=\bb{A}_W-\bb{K}$.
\end{theorem}

Two vertices are in the same walk partition if they have the same number of walks of length $0,1,2,\ldots$ starting from each of them. Since the number of subsets in the walk partition of graphs in Class A is $n-2$, which is also equal to the rank of $\bb{W}$, this walk partition is equitable \cite[Theorem 3]{powersulaiman}.

\begin{figure}[h]
\begin{center}
\includegraphics[width=0.5\textwidth]{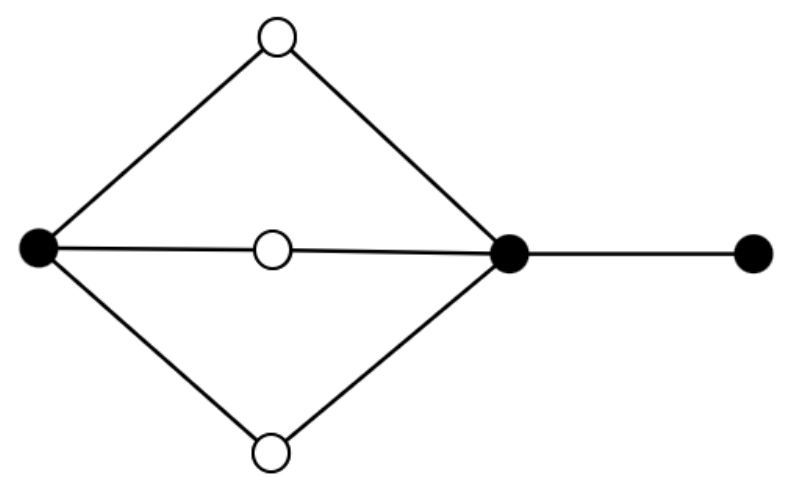}
\caption{A graph in Class A. The three white vertices are indexed by the three identical rows in $\bb{W}$. In this example, they are duplicates, so $\bb{A}=\bb{A}_W$ here.} \label{fig:classa}
\end{center}
\end{figure}

\subsection{Reconstruction of Class B}
Now suppose $\bb{W}$ has two pairs of identical rows: rows $i$ and $j$ are identical, and rows $p$ and $q$ are identical, so that $G$ is in Class B. The vectors $\bb{e}_i-\bb{e}_j$ and $\bb{e}_p-\bb{e}_q$ are clearly linearly independent vectors in $\ker(\bb{W}\trans)$, and since $\dim\ker(\bb{W}\trans)=2$, they span $\ker(\bb{W}\trans)$. Once again, the number of subsets in the walk partition of graphs in Class B is $n-2$, so by \cite[Theorem 3]{powersulaiman}, this walk partition is also equitable in this class.

The vectors $\bb{e}_i-\bb{e}_j$ and $\bb{e}_p-\bb{e}_q$ clearly have disjoint supports. By Theorem \ref{thm:criterion}, we have up to two adjacency matrices of the form $\bb{A}_t=\bb{A}_W+\bb{N}$ that have walk matrix $\bb{W}$, where $t$ may have either one or two possible values and $\bb{N}$ is the matrix whose principal submatrix indexed by $i$, $j$, $p$, $q$ is $\begin{pmatrix}\alpha & -\alpha & t & -t \\ -\alpha & \alpha & -t & t \\ t & -t & \beta & -\beta \\ -t & t & -\beta & \beta\end{pmatrix}$ and the rest of its entries are zeros. The values of $\alpha$ and $\beta$ are uniquely determined from \eqref{eqn:diag}.

Indeed, referring to \eqref{eqn:diag}, let $\bb{u}=\bb{e}_i-\bb{e}_j$ and $\bb{v}=\bb{e}_p-\bb{e}_q$, and substitute $r=i$ and $r=p$. We obtain $\alpha=-[\bb{A}_W]_{ii}$ and $\beta=-[\bb{A}_W]_{pp}$.

A similar argument to the one employed in the previous subsection proves that since $\bb{A}_W$ is zero on $\ker(\bb{W}\trans)$, the rows and columns indexed by $i$ and $j$, and those indexed by $p$ and $q$ are identical. This means that
$\bb{A}_W]_{ii}=[\bb{A}_W]_{jj}$ and $[\bb{A}_W]_{pp}=[\bb{A}_W]_{qq}$. The following lemma is another consequence of this argument.

\begin{lemma} \label{lem:fourequalentries}
Let $\bb{W}$ be the walk matrix of a graph, with $\rank(\bb{W})=n-2$, having two pairs of identical rows indexed by $i$, $j$ and $p$, $q$ respectively, and let $\bb{A}_W$ be as in \eqref{eqn:AW}. The entries $[\bb{A}_W]_{ip}$, $[\bb{A}_W]_{iq}$, $[\bb{A}_W]_{jp}$ and $[\bb{A}_W]_{jq}$ are equal.
\end{lemma}
Henceforth, we refer to the four equal entries in Lemma \ref{lem:fourequalentries} as $a$.

If we consider only these four entries in $\bb{A}_t$, we then have:
\[[\bb{A}_t]_{ip}=[\bb{A}_t]_{jq}=a+t;\quad[\bb{A}_t]_{iq}=[\bb{A}_t]_{jp}=a-t.\]
There are four cases:
\vspace{-\baselineskip}
\begin{enumerate}
\item $[\bb{A}_t]_{ip}=[\bb{A}_t]_{iq}=[\bb{A}_t]_{jp}=[\bb{A}_t]_{jq}=0$. Here $a=t=0$.
\item $[\bb{A}_t]_{ip}=[\bb{A}_t]_{iq}=[\bb{A}_t]_{jp}=[\bb{A}_t]_{jq}=1$. Here $a=1$ and $t=0$.
\item $[\bb{A}_t]_{ip}=[\bb{A}_t]_{jq}=0$, $[\bb{A}_t]_{iq}=[\bb{A}_t]_{jp}=1$. Here $a=\frac12$ and $t=-\frac12$.
\item $[\bb{A}_t]_{ip}=[\bb{A}_t]_{jq}=1$, $[\bb{A}_t]_{iq}=[\bb{A}_t]_{jp}=0$. Here $a=t=\frac12$.
\end{enumerate}

\subsubsection{The Class B1}
In the first two of the above cases, $t=0$, and this happens exactly when $a\in\{0,1\}$. Indeed, when $a=0$, the pairs $(i,p)$, $(i,q)$, $(j,p)$ and $(j,q)$ are all non-edges, while when $a=1$, the pairs $(i,p)$, $(i,q)$, $(j,p)$ and $(j,q)$ are all edges. Also, since $t=0$, the reconstruction is unique: $\bb{A}_t=\bb{A}_0=\bb{A}_W+\bb{N}$ where $\bb{N}$ is the matrix whose principal submatrix indexed by $i$, $j$, $p$, $q$ is $\begin{pmatrix}\alpha & -\alpha & 0 & 0 \\ -\alpha & \alpha & 0 & 0 \\ 0 & 0 & \beta & -\beta \\ 0 & 0 & -\beta & \beta\end{pmatrix}$ and the rest of its entries are zeros, $\alpha=-[\bb{A}_W]_{ii}$ (or $-[\bb{A}_W]_{jj}$) and $\beta=-[\bb{A}_W]_{pp}=-[\bb{A}_W]_{qq}$. We call this Class B1.

Furthermore,
\begin{align*}
\bb{A}(\bb{e}_i-\bb{e}_j)=\bb{N}(\bb{e}_i-\bb{e}_j) & =2\alpha(\bb{e}_i-\bb{e}_j); \\
\bb{A}(\bb{e}_p-\bb{e}_q)=\bb{N}(\bb{e}_p-\bb{e}_q) & =2\beta(\bb{e}_p-\bb{e}_q).
\end{align*}
Hence $i$ and $j$ are duplicates or coduplicates, and so are $p$ and $q$. The vertices labelled $i$ and $j$ are duplicates if $\alpha=0$ and are coduplicates if $\alpha=-\frac12$. The same thing holds for $\beta$ in the case of vertices $p$ and $q$.

We thus have the following theorem.

\begin{theorem}[Class B1 Reconstruction]
Let $\bb{W}$ be the walk matrix of a graph, with $\rank(\bb{W})=n-2$, having two pairs of identical rows indexed by $i$, $j$ and $p$, $q$ respectively, and let $a$ be any of the four equal entries referred to in Lemma \ref{lem:fourequalentries}. If $a\in\{0,1\}$, then there is a unique adjacency matrix $\bb{A}$ whose walk matrix is $\bb{W}$, and the graph $G$ with adjacency matrix $\bb{A}$ is in Class B1. Indeed, ${\bb{A}=\bb{A}_W-\bb{N}}$, where $\bb{N}$ is the matrix whose principal submatrix indexed by $i$, $j$, $p$, $q$ is $\begin{pmatrix}\alpha & -\alpha & 0 & 0 \\ -\alpha & \alpha & 0 & 0 \\ 0 & 0 & \beta & -\beta \\ 0 & 0 & -\beta & \beta\end{pmatrix}$ and the rest of its entries are zeros, $\alpha=[\bb{A}_W]_{ii}=[\bb{A}_W]_{jj}$ and $\beta=[\bb{A}_W]_{pp}=[\bb{A}_W]_{qq}$. Moreover, ${\{\alpha,\beta\}\subseteq\{0,\frac12\}}$. Additionally, the vertices $i$ and $j$ are duplicates or coduplicates in $G$ depending on whether $\alpha=0$ or $\alpha=\frac12$, and the same holds for vertices $p$ and $q$ with respect to the value of $\beta$.
\end{theorem}

\begin{figure}[h]
\begin{center}
\includegraphics[width=0.25\textwidth]{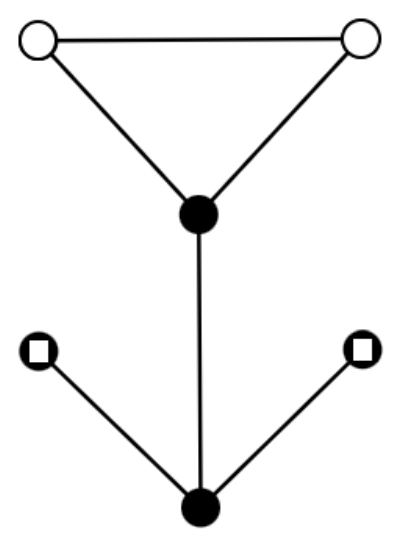}
\caption{A graph in Class B1. The white vertices are indexed by one pair of identical rows in $\bb{W}$, and the squared vertices are indexed by a second pair of identical rows in $\bb{W}$. In this example, the white circles are coduplicates, the squared vertices are duplicates, and there are no edges between these two pairs, so $a=0$.} \label{fig:classb1}
\end{center}
\end{figure}

\subsubsection{The Class B2}
Referring again to the four cases preceding the previous subsection, the last two cases both have $a=\frac12$. When $a=\frac12$, $t=\pm\frac12$, so here, the reconstruction is not unique. Indeed, we either have the edges $(i,q)$ and $(j,p)$ and the non-edges $(i,p)$ and $(j,q)$ --- this happens when $t=-\frac12$ --- or the non-edges $(i,q)$ and $(j,p)$ and the edges $(i,p)$ and $(j,q)$ --- this happens when $t=\frac12$. We call this Class B2.

Recalling the notation $\bb{u}=\bb{e}_i-\bb{e}_j$ and $\bb{v}=\bb{e}_p-\bb{e}_q$, we have
\[\bb{A}_{\pm\frac12}=\bb{A}_W-[\bb{A}_W]_{ii}\bb{u}\bb{u}\trans-[\bb{A}_W]_{pp}\bb{v}\bb{v}\trans\pm\tfrac12(\bb{u}\bb{v}\trans+\bb{v}\bb{u}\trans).\]
Note that
\[\bb{A}_{\pm\frac12}\bb{u}=-2[\bb{A}_W]_{ii}\bb{u}\pm\bb{v};\quad\bb{A}_{\pm\frac12}\bb{v}=-2[\bb{A}_W]_{pp}\bb{v}\pm\bb{u}.\]
Hence, in Class B2, neither $\bb{u}$ nor $\bb{v}$ are eigenvectors of $\bb{A}$, so neither the pair $(i,j)$ nor the pair $(p,q)$ are duplicates or coduplicates.

However, if $\ell\notin\{i,j,p,q\}$, then $[\bb{A}_{\pm\frac12}(\bb{e}_i-\bb{e}_j)]_\ell=[\bb{A}_{\pm\frac12}(\bb{e}_p-\bb{e}_q)]_\ell=0$. So even though $i$ and $j$ are neither duplicates nor coduplicates, they have the same neighbours outside the vertices in $\{i,j,p,q\}$, and the same is true for vertices $p$ and $q$.

Additionally, the two distinct reconstructed adjacency matrices $\bb{A}_{+\frac12}$ and $\bb{A}_{-\frac12}$ represent isomorphic graphs $G$ and $G^\prime$. This is because of the following argument. Suppose $\bb{P}$ is the permutation matrix such that ${\bb{P}\bb{e}_i=\bb{e}_j}$, ${\bb{P}\bb{e}_j=\bb{e}_i}$ and $\bb{P}\bb{e}_k=\bb{e}_k$ for all $k\notin\{i,j\}$. Then $\bb{P}\bb{A}_W\bb{P}=\bb{A}_W$, $\bb{P}\bb{u}=-\bb{u}$ and $\bb{P}\bb{v}=\bb{v}$. This means that
\begin{align*}
& \bb{P}\bb{A}_{+\frac12}\bb{P} \\ & =\bb{P}\bb{A}_W\bb{P}-[\bb{A}_W]_{ii}\bb{P}\bb{u}\bb{u}\trans\bb{P}-[\bb{A}_W]_{pp}\bb{P}\bb{v}\bb{v}\trans\bb{P}+\tfrac12(\bb{P}\bb{u}\bb{v}\trans\bb{P}+\bb{P}\bb{v}\bb{u}\trans\bb{P}) \\
& = \bb{A}_W-[\bb{A}_W]_{ii}\bb{u}\bb{u}\trans-[\bb{A}_W]_{pp}\bb{v}\bb{v}\trans+\tfrac12(-\bb{u}\bb{v}\trans-\bb{v}\bb{u}\trans)=\bb{A}_{-\frac12}.
\end{align*}
The above argument also works if we use a permutation matrix $\bb{P}^\prime$ that swaps rows $p$ and $q$ rather than rows $i$ and $j$. Note as well that the permutation representing the matrix $\bb{P}\bb{P}^\prime$ (or $\bb{P}^\prime\bb{P}$) is an automorphism of both $G$ and $G^\prime$, since $\bb{P}\bb{P}^\prime\bb{A}_{+\frac12}\bb{P}^\prime\bb{P}=\bb{P}\bb{A}_{-\frac12}\bb{P}=\bb{A}_{+\frac12}$. Thus, in both $G$ and $G^\prime$, $i$ and $j$ are similar vertices, and so are $p$ and $q$.

Finally, $\bb{u}\trans\bb{A}_{\pm\frac12}\bb{u}=-2[\bb{A}_{\pm\frac12}]_{ij}=-4[\bb{A}_W]_{ii}$, so $[\bb{A}_W]_{ii}=\frac12[\bb{A}_{\pm\frac12}]_{ij}$, which is either equal to $0$ or equal to $\frac12$. Hence $[\bb{A}_{+\frac12}]_{ij}=[\bb{A}_{-\frac12}]_{ij}$. In a similar vein, we also have $[\bb{A}_W]_{pp}=\frac12[\bb{A}_{\pm\frac12}]_{pq}\in\{0,\frac12\}$, and ${[\bb{A}_{+\frac12}]_{pq}=[\bb{A}_{-\frac12}]_{pq}}$.

We then obtain the following result.

\begin{theorem}[Class B2 Reconstruction]
Let $\bb{W}$ be the walk matrix of a graph, with $\rank(\bb{W})=n-2$, having two pairs of identical rows indexed by $i$, $j$ and $p$, $q$ respectively, and let $a$ be any of the four equal entries referred to in Lemma \ref{lem:fourequalentries}. If $a=\frac12$, then there are two adjacency matrices $\bb{A}_+$ and $\bb{A}_-$ whose walk matrix is $\bb{W}$, and the graphs having adjacency matrices $\bb{A}_\pm$ are isomorphic graphs in Class B2. Indeed, ${\bb{A}_\pm=\bb{A}_W-\bb{N}\pm\frac12\bb{M}}$, where $\bb{N}$ is a zero matrix except for its principal submatrix indexed by $i$, $j$, $p$, $q$, which is $\begin{pmatrix}\alpha & -\alpha & 0 & 0 \\ -\alpha & \alpha & 0 & 0 \\ 0 & 0 & \beta & -\beta \\ 0 & 0 & -\beta & \beta\end{pmatrix}$, $\bb{M}$ is a zero matrix except for its principal submatrix indexed by $i$, $j$, $p$, $q$, which is $\begin{pmatrix}0 & 0 & 1 & -1 \\ 0 & 0 & -1 & 1 \\ 1 & -1 & 0 & 0 \\ -1 & 1 & 0 & 0\end{pmatrix}$, ${\alpha=[\bb{A}_W]_{ii}=[\bb{A}_W]_{jj}}$ and $\beta=[\bb{A}_W]_{pp}=[\bb{A}_W]_{qq}$. Moreover, ${\{\alpha,\beta\}\subseteq\{0,\frac12\}}$, and the vertices $i$ and $j$ are
nonadjacent in both graphs if $\alpha=0$, and adjacent in both graphs if $\alpha=\frac12$. The analogous statement holds for vertices $p$ and $q$ with respect to $\beta$.
\end{theorem}

\begin{figure}[h]
\begin{center}
\includegraphics[width=0.25\textwidth]{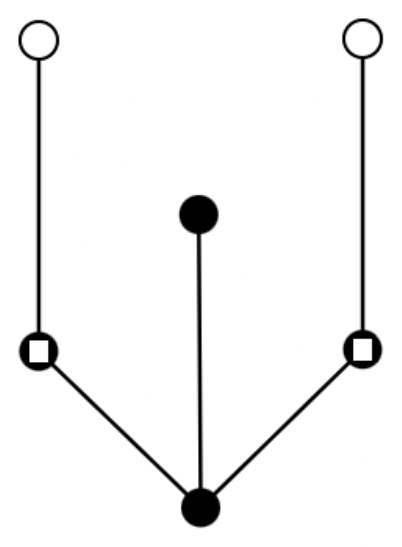}
\caption{A graph in Class B2. The white vertices and the squared vertices mark the two pairs of identical rows of $\bb{W}$. The edges between these two pairs of vertices form a matching. Swapping the labels within either pair gives the other labelled reconstruction, which represents an isomorphic graph.} \label{fig:classb2}
\end{center}
\end{figure}

\section{Reconstruction of Class C}
We now move on to Class C. In this class, there is exactly one pair of rows $i$ and $j$ in $\bb{W}$ that are identical, and no other identical rows. Hence, if we let $\bb{u}=\bb{e}_i-\bb{e}_j$, then $\bb{u}\in\ker(\bb{W}\trans)$. We now find a second nonzero vector $\bb{v}\in\ker(\bb{W}\trans)$ such that $\bb{v}\trans\bb{u}=0$. Note that $[\bb{v}]_i=[\bb{v}]_j$ and $\{\bb{u},\bb{v}\}$ is a basis for $\ker(\bb{W}\trans)$. Furthermore, by the same reasoning as that employed in Section 3, since the $\nth{i}$ and $\nth{j}$ rows of $\bb{W}$ are identical, $\bb{A}_W$ has equal $\nth{i}$ and $\nth{j}$ rows and equal $\nth{i}$ and $\nth{j}$ columns, so $[\bb{A}_W]_{ii}=[\bb{A}_W]_{jj}$.

Now suppose $[\bb{v}]_i=[\bb{v}]_j\ne 0$. Without loss of generality, let $[\bb{v}]_i$ and $[\bb{v}]_j$ be both $1$. By substituting $r=i$ in \eqref{eqn:diag}, we get $\alpha+\beta+2\gamma=-[\bb{A}_W]_{ii}$. By putting $r=j$ in the same equation, we obtain $\alpha+\beta-2\gamma=-[\bb{A}_W]_{jj}$. Hence $4\gamma=[\bb{A}_W]_{jj}-[\bb{A}_W]_{ii}$, so $\gamma=0$. Now choose an index $k\notin\{i,j\}$ such that $[\bb{v}]_k\ne 0$; this must exist since $\bb{j}\trans\bb{v}=0$. Substituting $r=k$ in $\eqref{eqn:diag}$, we obtain $\beta([\bb{v}]_k)^2=-[\bb{A}_W]_{kk}$. Hence
\[\alpha=\frac{[\bb{A}_W]_{kk}}{([\bb{v}]_k)^2}-[\bb{A}_W]_{ii};\quad \beta=-\frac{[\bb{A}_W]_{kk}}{([\bb{v}]_k)^2};\quad\gamma=0.\]
Now suppose $[\bb{v}]_i=[\bb{v}]_j=0$. Here, $\bb{u}$ and $\bb{v}$ have disjoint supports. By Theorem \ref{thm:criterion}, $\bb{A}_t=\bb{C}+t\,\bb{S}$, where $\bb{C}=\bb{A}_W+\alpha\,\bb{u}\bb{u}\trans+\beta\,\bb{v}\bb{v}\trans$, $\bb{S}=\bb{u}\bb{v}\trans+\bb{v}\bb{u}\trans$ and $t$ may take at most two possible values. As before, let the index $k$ be such that $[\bb{v}]_k\ne 0$; without loss of generality, let $[\bb{v}]_k=1$. From the proof of Theorem \ref{thm:criterion}, $\alpha=-[\bb{A}_W]_{ii}=-[\bb{A}_W]_{jj}$ and $\beta=-[\bb{A}_W]_{kk}$. Hence $\bb{C}=\bb{A}_W-[\bb{A}_W]_{ii}\,\bb{u}\bb{u}\trans-[\bb{A}_W]_{kk}\,\bb{v}\bb{v}\trans$ is known completely.

From the equation $\bb{A}_t=\bb{C}+t\,\bb{S}$, we have $[\bb{A}_t]_{ik}=[\bb{C}]_{ik}+t\,[\bb{S}]_{ik}$ and $[\bb{A}_t]_{jk}=[\bb{C}]_{jk}+t\,[\bb{S}]_{jk}$. But $[\bb{S}]_{ik}=[\bb{v}]_k=1$ and $[\bb{S}]_{jk}=-[\bb{v}]_k=-1$. On the other hand, $[\bb{C}]_{ik}=[\bb{A}_W]_{ik}=[\bb{A}_W]_{jk}=[\bb{C}]_{jk}=d$. Hence
\[[\bb{A}_t]_{ik}=d+t;\quad[\bb{A}_t]_{jk}=d-t.\]
This means that
\[2d=[\bb{A}_t]_{ik}+[\bb{A}_t]_{jk};\quad 2t=[\bb{A}_t]_{ik}-[\bb{A}_t]_{jk}.\]
If $[\bb{A}_t]_{ik}=[\bb{A}_t]_{jk}$, then $t=0$; additionally, $d=0$ if $k$ is  adjacent to neither $i$ nor $j$, or $d=1$ if $k$ is adjacent to both $i$ and $j$. In this case, there would only be one unique adjacency matrix $\bb{A}_0=\bb{C}$ having walk matrix $\bb{W}$.

If $[\bb{A}_t]_{ik}+[\bb{A}_t]_{jk}=1$, then $d=\frac12$ and $t=\pm\frac12$. Thus, the only candidates matrices having the same walk matrix $\bb{W}$ are $\bb{A}_{\pm\frac12}=\bb{C}\pm\frac12\,\bb{S}$. Since $\bb{W}$ is the walk matrix of a graph, at least one of $\bb{A}_{+\frac12}$ and $\bb{A}_{-\frac12}$ is an adjacency matrix. The permutation matrix $\bb{P}$ of Section 3 that transposes $i$ and $j$ interchanges $\bb{A}_{+\frac12}$ and $\bb{A}_{-\frac12}$, since $\bb{P}\bb{A}_{+\frac12}\bb{P}=\bb{A}_{-\frac12}$. Hence $\bb{A}_{\pm\frac12}$ are both adjacency matrices, and the same transposition is an isomorphism between the graphs they represent.

\subsection{The Classes C1, C2a and C2b}
We thus distinguish between three options which arose in the previous argument.
\vspace{-\baselineskip}
\begin{enumerate}
\item If $[\bb{v}]_i=[\bb{v}]_j\ne 0$, then there is one unique adjacency matrix whose walk matrix is $\bb{W}$.
\item If $[\bb{v}]_i=[\bb{v}]_j=0$, then let $\bb{C}=\bb{A}_W-[\bb{A}_W]_{ii}\,\bb{u}\bb{u}\trans-[\bb{A}_W]_{kk}\,\bb{v}\bb{v}\trans$, where $k\in\supp(\bb{v})$ and $\bb{v}$ is rescaled such that $[\bb{v}]_k=1$.
\begin{enumerate}
\item If $[\bb{C}]_{ik}\in\{0,1\}$, then there is one unique adjacency matrix whose walk matrix is $\bb{W}$.
\item If $[\bb{C}]_{ik}=\frac12$, then there are two adjacency matrices whose walk matrix is $\bb{W}$, representing two isomorphic graphs.
\end{enumerate}
\end{enumerate}
Graphs satisfying case 1. are in Class C1. Graphs satisfying case 2.(a) are in Class C2a. Graphs satisfying case 2.(b) are in Class C2b.

Note that if a graph is in either Class C1 or Class C2a, then the adjacency matrix $\bb{A}=\bb{A}_W+\alpha\,\bb{u}\bb{u}\trans+\beta\,\bb{v}\bb{v}\trans$ for some $\alpha$ and $\beta$, so $\bb{A}\bb{u}=2\alpha\,\bb{u}$. This means that $\bb{e}_i-\bb{e}_j$ would be an eigenvector of $\bb{A}$, so the vertices $i$ and $j$ would be duplicates or coduplicates in $G$. This is not the case for graphs in Class C2b, because $\bb{A}_{\pm\frac12}\bb{u}=2\alpha\,\bb{u}\pm\bb{v}$, so $\bb{u}$ would not be an eigenvector of $\bb{A}_{\pm\frac12}$.

We have the following two results.

\begin{theorem}[Class C1 Reconstruction]
Let $\bb{W}$ be the walk matrix of a graph, with $\rank(\bb{W})=n-2$, having exactly one pair of identical rows indexed $i$ and $j$, and let $\bb{A}_W$ be as in \eqref{eqn:AW}. Let $\bb{u}=\bb{e}_i-\bb{e}_j$ and let $\bb{v}$ be a nonzero vector in $\ker(\bb{W}\trans)$. If $[\bb{v}]_i=[\bb{v}]_j\ne 0$, then rescale $\bb{v}$ such that ${[\bb{v}]_i=[\bb{v}]_j=1}$. There is a unique adjacency matrix \[\bb{A}=\bb{A}_W+\left(\frac{[\bb{A}_W]_{kk}}{([\bb{v}]_k)^2}-[\bb{A}_W]_{ii}\right)\bb{u}\bb{u}\trans-\frac{[\bb{A}_W]_{kk}}{([\bb{v}]_k)^2}\bb{v}\bb{v}\trans\]
whose walk matrix is $\bb{W}$, where $k\notin\{i,j\}$ is chosen such that $[\bb{v}]_k\ne 0$. Moreover, the vertices $i$ and $j$ in the graph represented by $\bb{A}$ are duplicates or coduplicates, and $G$ is in Class C1.
\end{theorem}

\begin{figure}[h]
\begin{center}
\includegraphics[width=0.42\textwidth]{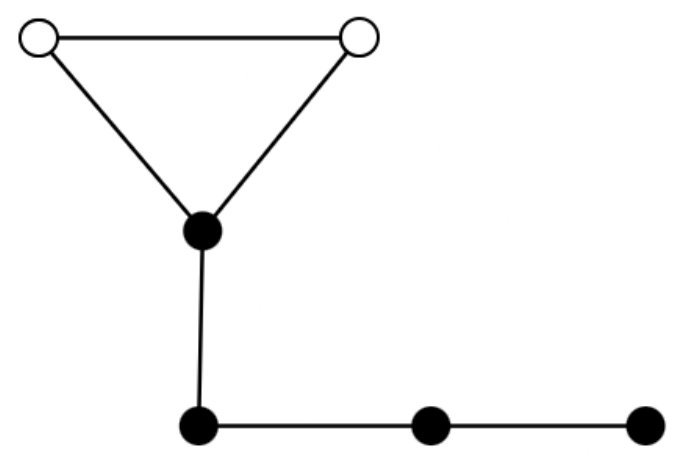} \;\includegraphics[width=0.55\textwidth]{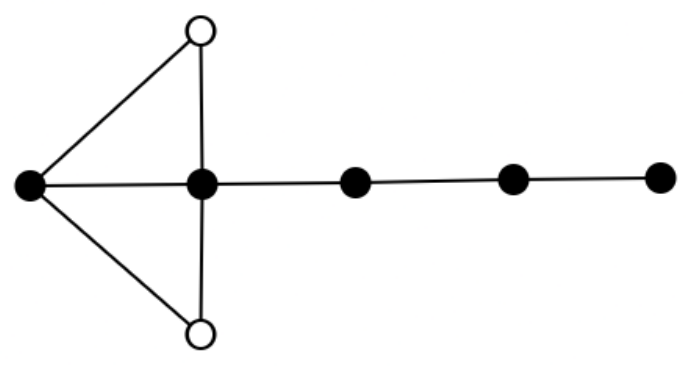}
\caption{The graph on the left is in Class C1, while that on the right is in Class C2a. In both graphs, the white vertices are indexed by the pair of identical rows $i$ and $j$ in $\bb{W}$. In the graph in Class C1, the second basis vector $\bb{v}$, chosen orthogonal to $\bb{e}_i-\bb{e}_j$, is nonzero at the marked vertices. In the graph in Class C2a, it vanishes there. Taking $k$ to be the leftmost vertex gives $[\bb{C}]_{ik}=[\bb{C}]_{jk}=1$, so requiring both corresponding entries to be binary forces $t$ to be zero.} \label{fig:classc1c2a}
\end{center}
\end{figure}

\begin{theorem}[Class C2a/C2b Reconstruction]
Let $\bb{W}$ be the walk matrix of a graph, with $\rank(\bb{W})=n-2$, having exactly one pair of identical rows indexed $i$ and $j$ and let $\bb{A}_W$ be as in \eqref{eqn:AW}. Let $\bb{u}=\bb{e}_i-\bb{e}_j$ and let $\bb{v}$ be a nonzero vector in $\ker(\bb{W}\trans)$. If $[\bb{v}]_i=[\bb{v}]_j=0$, then let ${\bb{C}=\bb{A}_W-[\bb{A}_W]_{ii}\,\bb{u}\bb{u}\trans-[\bb{A}_W]_{kk}\,\bb{v}\bb{v}\trans}$, where $k$ is chosen such that $[\bb{v}]_k=1$ (rescaling $\bb{v}$ if necessary).
\vspace{-\baselineskip}
\begin{enumerate}
\item[a.] If $[\bb{C}]_{ik}\in\{0,1\}$, then there is one unique adjacency matrix ${\bb{A}=\bb{C}}$ whose walk matrix is $\bb{W}$, and the vertices $i$ and $j$ in the graph $G$ represented by $\bb{A}$ are duplicates or coduplicates. Moreover, $G$ is in Class C2a.
\item[b.] If $[\bb{C}]_{ik}=\frac12$, then ${\bb{A}_\pm=\bb{C}\pm\frac12(\bb{u}\bb{v}\trans+\bb{v}\bb{u}\trans)}$ are the two adjacency matrices having walk matrix $\bb{W}$, and the two graphs represented by $\bb{A}_\pm$ are isomorphic, asymmetric and in Class C2b.
\end{enumerate}
\end{theorem}

\begin{figure}[h]
\begin{center}
\includegraphics[width=0.5\textwidth]{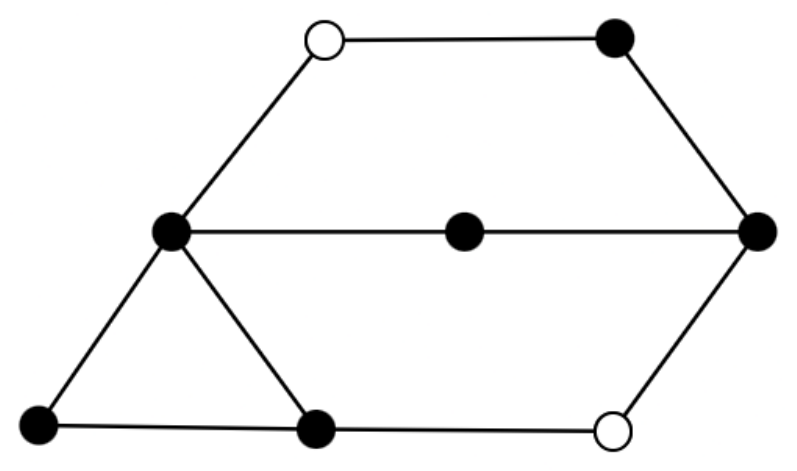}
\caption{A graph in Class C2b. The white vertices are indexed by the pair of identical rows $i$ and $j$ in $\bb{W}$, but have different neighbours. Swapping their labels $i$ and $j$ gives the other labelled reconstruction, which is isomorphic to the one depicted above.} \label{fig:classc2b}
\end{center}
\end{figure}

\section{Reconstruction of Class D}
We finally focus on walk matrices $\bb{W}$ whose rows are all distinct. Let $\{\bb{u},\bb{v}\}$ be any basis for $\ker(\bb{W}\trans)$. For this class, we invoke Theorem \ref{thm:criterion} directly to determine the possible adjacency matrices having walk matrix $\bb{W}$ for graphs in Class D. We form matrix $\bb{L}$ as in \eqref{eqn:L} from any basis of $\ker(\bb{W}\trans)$. If $\rank(\bb{L})=3$, then the diagonal equations determine the unique reconstruction. If $\rank(\bb{L})=2$, then the construction preceding Proposition \ref{prop:rankL} gives a basis with disjoint supports. In that basis, Theorem \ref{thm:criterion} gives two candidate matrices, and testing their off-diagonal entries determines which are adjacency matrices.

\subsection{The Classes D1, D2a and D2b}
If $\rank(\bb{L})=3$, then the graph represented by the unique adjacency matrix obtained by our procedure is in Class D1. If $\rank(\bb{L})=2$ and our reconstruction procedure yields one unique graph, then that graph is in Class D2a, otherwise the two graphs obtained by our procedure, both having the same walk matrix, are both in Class D2b. Note that by the first paragraph of Section 3.2, these two graphs $G_1$ and $G_2$ having the same walk matrix would be asymmetric and nonisomorphic, since $\bb{W}$ has distinct rows. Class D2b is thus the only subclass that contains pairs of nonisomorphic graphs having the same walk matrix.

\begin{theorem}[Class D1 Reconstruction]
Let $\bb{W}$ be the walk matrix of a graph, with $\rank(\bb{W})=n-2$, having distinct rows. Let $\bb{A}_W$ be as in \eqref{eqn:AW}, let $\{\bb{u},\bb{v}\}$ be a basis of $\ker(\bb{W}\trans)$ and let $\bb{L}$ be as in \eqref{eqn:L}. If $\bb{L}$ has rank three, then there is a unique adjacency matrix  $\bb{A}=\bb{A}_W+\alpha\,\bb{u}\bb{u}\trans+\beta\,\bb{v}\bb{v}\trans+\gamma(\bb{u}\bb{v}\trans+\bb{v}\bb{u}\trans)$ with walk matrix $\bb{W}$, where
\[\begin{pmatrix}\alpha & \beta & \gamma\end{pmatrix}\trans=-(\bb{L}\trans\bb{L})^{-1}\bb{L}\trans\begin{pmatrix}[\bb{A}_W]_{11} & [\bb{A}_W]_{22} & \cdots & [\bb{A}_W]_{nn}\end{pmatrix}\trans\]
and the graph represented by $\bb{A}$ is asymmetric and in Class D1.
\end{theorem}

\begin{figure}[h]
\begin{center}
\includegraphics[width=0.42\textwidth]{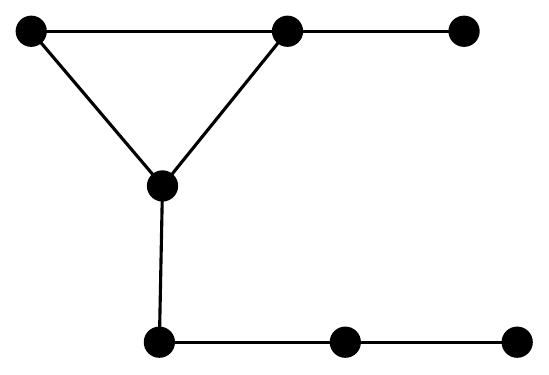}\qquad\qquad\includegraphics[width=0.32\textwidth]{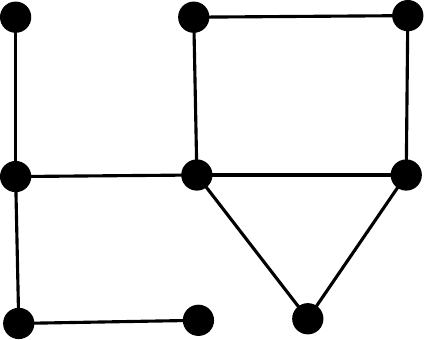}
\caption{The graph on the left is in Class D1, while that on the right is in Class D2a. Both are asymmetric and have distinct walk matrix rows. For the graph in Class D1, $\rank(\bb{L})=3$, while for the graph in Class D2a, $\rank(\bb{L})=2$ and exactly one of the two candidates passes the binary entry test.} \label{fig:classd1}
\end{center}
\end{figure}

\begin{theorem}[Class D2a/D2b Reconstruction] \label{thm:recond2ad2b}
Let $\bb{W}$ be the walk matrix of a graph, with $\rank(\bb{W})=n-2$, having distinct rows. Let $\bb{A}_W$ be as in \eqref{eqn:AW}, let $\{\bb{u},\bb{v}\}$ be a basis of $\ker(\bb{W}\trans)$ with disjoint supports, and let $p\in\supp(\bb{u})$ and ${q\in\supp(\bb{v})}$. There are at most two distinct adjacency matrices with walk matrix $\bb{W}$ of the form $\bb{A}_t=\bb{C}+t\,\bb{S}$, where ${\bb{C}=\bb{A}_W-\dfrac{[\bb{A}_W]_{pp}}{([\bb{u}]_p)^2}\bb{u}\bb{u}\trans-\dfrac{[\bb{A}_W]_{qq}}{([\bb{v}]_q)^2}\bb{v}\bb{v}\trans}$, $\bb{S}=\bb{u}\bb{v}\trans+\bb{v}\bb{u}\trans$ and the value of $t\in \left\{-\dfrac{[\bb{C}]_{pq}}{[\bb{u}]_p[\bb{v}]_q},\dfrac{1-[\bb{C}]_{pq}}{[\bb{u}]_p[\bb{v}]_q}\right\}$.
\vspace{-\baselineskip}
\begin{enumerate}
\item[a.] If $\bb{A}_t$ is an adjacency matrix for only one of these two values of $t$, then the graph represented by $\bb{A}_t$ is an asymmetric graph in Class D2a.
\item[b.] If both possible values of $t$ yield adjacency matrices, then the two graphs represented by these two adjacency matrices are nonisomorphic, asymmetric and in Class D2b.
\end{enumerate}
\end{theorem}

\begin{figure}[h]
\begin{center}
\includegraphics[width=\textwidth]{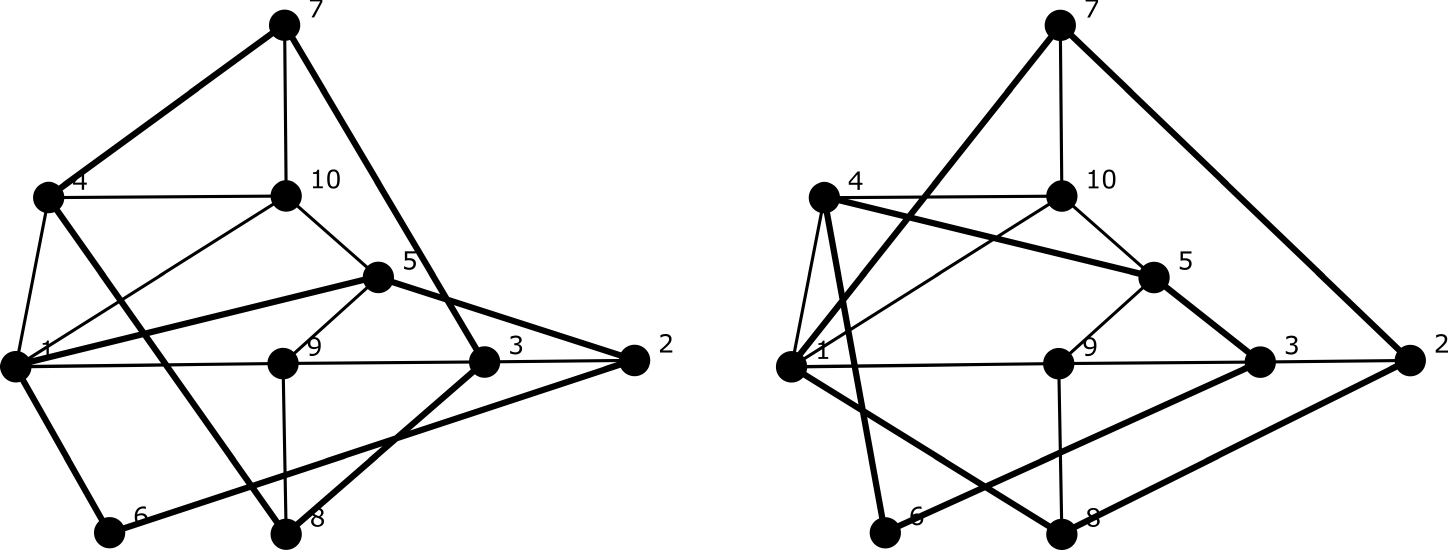}
\caption{Two asymmetric, nonisomorphic graphs in Class D2b that have the same walk matrix. Here, $\rank(\bb{L})=2$ and both candidates in Theorem \ref{thm:recond2ad2b} pass the binary entry test. Their adjacency matrices differ exactly in the entries between the two nullspace supports $\{1,2,3,4\}$ and $\{5,6,7,8\}$, resulting in the distinguishing bold edges of either graph above. These graphs are the same examples shown in \cite[Fig.~4]{lvliuwangwang}, using the labelling in \cite[Section 4]{zhuyue}.} \label{fig:classd2b}
\end{center}
\end{figure}

\section{Conclusion}
We have given explicit formulae for recovering every adjacency matrix compatible with a walk matrix $\bb{W}$ of rank $n-2$. The classification into nine classes distinguishes three outcomes. In Classes A, C1 and D1, the diagonal equations \eqref{eqn:diag} determine the adjacency matrix uniquely. In Classes B1, C2a and D2a, the same diagonal equations leave one free coefficient, and the off-diagonal binary conditions determine its unique admissible value. In Classes B2, C2b and D2b, two values of this coefficient give adjacency matrices.

This distinction complements the characterization of Zhu and Yue \cite{zhuyue}, who show that two distinct labelled graphs with the same walk matrix of corank two are related by reciprocal WQH switching. In our formulation, matrix $\bb{L}$ of \eqref{eqn:L} having rank two is equivalent to the existence of a disjoint support basis $\{\bb{u},\bb{v}\}$ of $\ker(\bb{W}\trans)$, and the matrix $\bb{u}\bb{v}\trans+\bb{v}\bb{u}\trans$ gives the direction along which the two candidates differ. Classes B1, C2a and D2a show why the off-diagonal binary conditions test is essential even when such a basis exists.

The three classes admitting two labelled reconstructions (Class B2, C2b and D2b) can also be distinguished in terms of the disjointly supported basis $\{\bb{u},\bb{v}\}$ used in \cite[Theorem 1.1]{zhuyue}. As already mentioned in this work, rows $i$ and $j$ of $\bb{W}$ are identical if and only if $\bb{e}_i-\bb{e}_j\in\ker(\bb{W}\trans)$. Since both $\bb{u}$ and $\bb{v}$ are orthogonal to $\bb{j}$, each has at least two nonzero coordinates. Their supports are disjoint, so a linear combination involving both vectors has at least four nonzero coordinates. It follows that each repeated row pair corresponds to a basis vector with support of size two, and the converse is also true. Thus, both supports have size two in Class B2, exactly one has size two in Class C2b, and neither has size two in Class D2b.

Each support of size two gives a transposition that interchanges the two reconstructions \cite[Proposition 4.2]{zhuyue}. Thus, the reconstructions are isomorphic in Classes B2 and C2b. In Class D2b, all rows of $\bb{W}$ are distinct, so any isomorphism between the two reconstructions would have to fix every vertex. We thus have the following concluding result.

\begin{theorem}
If two distinct adjacency matrices have the same walk matrix $\bb{W}$ of corank two, then the graphs represented by these adjacency matrices are nonisomorphic if and only if $\bb{W}$ has distinct rows.
\end{theorem}

\end{document}